\documentclass[11pt]{amsart}
\usepackage{amsmath,amssymb,amsthm}
\usepackage[inline]{enumitem}
\usepackage[T1]{fontenc}
\usepackage{lmodern}
\usepackage[colorlinks=true,linkcolor=blue,citecolor=blue,urlcolor=blue]{hyperref}
\newcommand{\B}{\mathcal{B}(X)}
\newcommand{\T}{\mathbb{T}}
\newcommand{\C}{\mathbb{C}}
\newcommand{\Z}{\mathbb{Z}}
\newcommand{\R}{\mathbb{R}}
\DeclareMathOperator{\Hom}{Hom}
\newcommand{\norm}[1]{\|#1\|}
\newcommand{\Hexp}{\Hom_{\exp}}
\newcommand{\Ec}{E^{c}}
\newcommand{\Per}{\mathcal{L}}
\theoremstyle{plain}
\newtheorem{theorem}{Theorem}[section]
\newtheorem{lemma}[theorem]{Lemma}
\newtheorem{proposition}[theorem]{Proposition}
\newtheorem{corollary}[theorem]{Corollary}
\newtheorem*{theoremA}{Theorem A}
\newtheorem*{theoremB}{Theorem B}
\newtheorem*{theoremC}{Theorem C}
\newtheorem*{theoremD}{Theorem D}
\newcommand{\introcornum}{}
\newtheorem*{introcorx}{Corollary~\introcornum}
\newenvironment{introcor}[1]{\renewcommand{\introcornum}{\ref{#1}}\begin{introcorx}}{\end{introcorx}}
\theoremstyle{remark}
\newtheorem{remark}[theorem]{Remark}
\title[Homoclinic points of operators with shadowing]{Homoclinic points of operators with the shadowing property: construction, decay and density}
\author{Alexander Arbieto}
\address[A. Arbieto]{
	Universidade Federal do Rio de Janeiro, Instituto de Matem\'atica,
	Av. Athos da Silveira Ramos, 149,
	21941-909, Rio de Janeiro, Brazil
}
\email{arbieto@im.ufrj.br}
\begin{document}
\begin{abstract}
A vector $p$ is homoclinic for an invertible operator $T$ if $T^np\to0$ as $n\to\pm\infty$. Dragi\v{c}evi\'c and Pituk recently proved that an invertible operator on a Banach space is hyperbolic if and only if it has the shadowing property and no non-zero homoclinic points. Here we look at the homoclinic points themselves. Wherever the single-valued extension property fails on the unit circle, we build them as Fourier coefficients of fields of eigenvectors, with stretched exponential decay; this gives a second proof of their theorem, in which the homoclinic points are written down. We also prove that, under the shadowing property, exponentially homoclinic points are dense in the vectors with bounded orbit, and that every eigenvector with eigenvalue on the unit circle lies on a holomorphic field of eigenvectors on an annulus, whose Laurent coefficients form an exponentially homoclinic orbit. Finally, we answer a question of Lee and Morales, and show that shadowing, average shadowing and asymptotic average shadowing are equivalent for invertible operators.
\end{abstract}
\maketitle
\section{Introduction}

This paper deals with the dynamics of linear operators (see~\cite{BM,GEP}). In this setting, $X$ will denote a complex Banach space and $\B$ the algebra of bounded operators on $X$. So, we want to investigate the dynamics of operators $T\in \B$.

A well-known class of operators is the class of hyperbolic ones. We denote by $\T=\{\lambda \in \C;\ |\lambda|=1\}$ the unit circle and, for $A\in\B$, by $\sigma(A)=\{\lambda\in \C;\ A-\lambda I\text{ is not invertible}\}$ the spectrum of $A$. We say that an invertible operator $T$ is \emph{hyperbolic} if $\sigma(T)\cap\T=\emptyset$. In this case, it is well known that there exists a splitting $X=X_s\oplus X_u$ into closed $T$-invariant subspaces with $r(T|_{X_s})<1$ and $r(T^{-1}|_{X_u})<1$, where $r(A)$ denotes the spectral radius of $A$.

In general, given an invertible $T$, we can define the stable and unstable subspaces
\[
W^s=\{x:\ T^nx\to0\} \quad\text{and}\quad W^u=\{x:\ T^{-n}x\to0\}.
\]
This allows us to define $\Hom(T)=W^s\cap W^u$, the set of \emph{homoclinic points}. It is a $T$-invariant linear subspace, not necessarily closed. Moreover, if $T$ is hyperbolic then $W^s=X_s$ and $W^u=X_u$, so $\Hom(T)=\{0\}$.

Another feature of hyperbolic operators is the \emph{shadowing property}. A sequence $(y_n)_{n\in\Z}$ is a \emph{$\delta$-pseudo-orbit} if $\norm{y_{n+1}-Ty_n}\le\delta$ for all $n$. We say that $T$ has the shadowing property if for every $\varepsilon>0$ there is $\delta>0$ such that every $\delta$-pseudo-orbit is \emph{$\varepsilon$-shadowed} by an orbit, that is, there is $x\in X$ with $\norm{y_n-T^nx}\le\varepsilon$ for all $n$.

Morales and Linh~\cite[Question~1.1]{ML} (see also~\cite[Question~5.1]{Mor}) asked whether these two features characterize hyperbolicity, and Dragi\v{c}evi\'c and Pituk recently answered this question in the affirmative.

\begin{theorem}[Dragi\v{c}evi\'c--Pituk {\cite[Thm.~2.8]{DP1}}]\label{thm:DP}
An invertible operator $T$ on a Banach space is hyperbolic if and only if it has the shadowing property and no non-zero homoclinic points.
\end{theorem}

Their proof goes by contradiction: if $T$ has the shadowing property and is not hyperbolic, then assuming $\Hom(T)=\{0\}$ leads, through a duality argument, to an impossibility. So the homoclinic points are never seen. The purpose of this paper is to look at them. How can we build them? How fast do their orbits go to zero? Where do they live?

\subsection*{Building homoclinic points}
An eigenvector $v$ of $T$ whose eigenvalue lies on $\T$ is the opposite of a homoclinic point: its orbit neither grows nor decays, it just rotates. One such vector alone is useless for us. But a whole family of them, moving with the eigenvalue, can be superposed in such a way that the phases cancel in the future and in the past. This superposition is a Fourier coefficient, and Fourier analysis has a well-known duality: \emph{the more regular a function is, the faster its Fourier coefficients decay}.

Let us fix the words. A \emph{field of eigenvectors} on a set $U\subset\C$ is a map $F\colon U\to X$ with $TF(\lambda)=\lambda F(\lambda)$ for every $\lambda\in U$; we allow it to vanish at some points. On the circle we shall often use the angle as parameter, and then a field of eigenvectors is a map $f$ with $Tf(\theta)=e^{i\theta}f(\theta)$. Integrating fields of eigenvectors on $\T$ against characters is a classical tool in linear dynamics (see Bayart--Grivaux~\cite{BG04} and~\cite[Ch.~9]{GEP}); here we read the resulting vectors as homoclinic points, and we look at their decay.

Where do such families come from? Exactly from the failure of a classical property of local spectral theory. Recall that $T\in\B$ has the \emph{single-valued extension property} (SVEP) at $\lambda_0\in\C$ if, for every open disc $\Delta$ centred at $\lambda_0$, the only holomorphic map $f\colon\Delta\to X$ with $(T-\lambda I)f(\lambda)=0$ on $\Delta$ is $f\equiv0$ (see~\cite{LN,Aie}). So SVEP fails at $\lambda_0$ precisely when there is a non-zero holomorphic field of eigenvectors on a disc centred at $\lambda_0$.

\begin{theoremA}
Let $T\in\B$ be invertible, and suppose that $T$ fails SVEP at some point of $\T$. Then, for every $s>1$, there are $p\in\Hom(T)$, $p\neq0$, and constants $C,\gamma>0$ such that
\[
\norm{T^np}\le C\exp\big(-\gamma\,|n|^{1/s}\big)\qquad(n\in\Z).
\]
\end{theoremA}

Where can we find points at which SVEP fails? A classical result of Finch~\cite[Thm.~2]{Fin} gives a simple answer: if $T-\lambda_0I$ is surjective but not injective, then $T$ fails SVEP at $\lambda_0$. The reason is that a surjective operator can be inverted locally along a power series, and this power series moves an eigenvector with its eigenvalue (we recall the argument in Section~\ref{s.fourier}). So Theorem~A applies as soon as some $\lambda_0\in\T$ is an eigenvalue of $T$ at which $T-\lambda_0I$ is onto.

This is exactly what the shadowing property provides. If $T$ has the shadowing property, then $T-\lambda I$ is onto for every $\lambda\in\T$; this is the easy half of the spectral characterization of shadowing of Dragi\v{c}evi\'c and Pituk~\cite[Thm.~2.2]{DP1}, and we include an elementary averaging proof of it. If, moreover, $T$ is not hyperbolic, then some $\lambda_0\in\T$ lies in the spectrum, and an operator $T-\lambda_0I$ which is onto but not invertible cannot be injective. So $\lambda_0$ is an eigenvalue, and Theorem~A applies. This gives a second proof of Theorem~\ref{thm:DP}, self-contained, in which the homoclinic points are given by explicit formulas (Corollary~\ref{c.constructive}).

In fact much more is true. As observed by Bernardes and Bonilla~\cite[Thm.~18, Cor.~19]{BB}, under the shadowing property a non-hyperbolic operator has every point of $\T$ as an eigenvalue, and it fails SVEP at every point of $\T$ (Corollary~\ref{c.alleigen}). Read backwards, this says that an invertible operator with the shadowing property which has SVEP at a single point of $\T$ is hyperbolic; for operators with SVEP at every point of $\C$ this was observed in~\cite[Rem.~2.11]{DP1} and~\cite[Thm.~13]{BB}. Theorem~A looks at the other side of this picture: the failure of SVEP is not only an obstruction to hyperbolicity, it is a source of homoclinic points.

The decay in Theorem~A is governed by the regularity of the field. A local holomorphic field, cut off to live on the whole circle, is smooth, and it already gives orbits decaying faster than any power of $|n|$; a Gevrey cut-off pushes this to the stretched exponential decay of Theorem~A, for any $s>1$. But no cut-off can do better: a cut-off field vanishes on an arc, so it cannot be analytic, while exponential decay would force the field to be holomorphic on a whole annulus around the circle (Remark~\ref{r.noexp}). Building such a field is a global problem, which the elementary methods of Theorem~A do not solve.

\subsection*{Exponentially homoclinic points}
The shadowing property solves it. Our tool is a Green operator. Shadowing a pseudo-orbit $(y_n)$ is the same as solving the linear equation $x_{n+1}=Tx_n+z_n$, where $z_n=y_{n+1}-Ty_n$ are the errors of the pseudo-orbit, and the shadowing error is the size of $x$. For a hyperbolic operator this equation is solved by the Green function of the splitting: the errors of the past are pushed forward along the stable direction, and those of the future are pulled back along the unstable one. An operator with the shadowing property need not have such a splitting, but Dragi\v{c}evi\'c and Pituk~\cite{DP1} built a nonlinear substitute: a kernel of maps $C_n\colon X\to X$, $n\in\Z$, with $\norm{C_n(v)}\le Mt^{|n|}\norm v$ for some $t\in(0,1)$, which solves the equation for a single impulse. Convolving with it, we get a Green operator which sends bounded sequences to bounded sequences and null sequences to null sequences.

Lee and Morales proved that, under their $L$-shadowing property (see Section~\ref{s.green}), every vector with bounded orbit is a limit of homoclinic points~\cite[Lemma~12]{LM}: they switch off a bounded orbit slowly, in the past and in the future, and shadow the resulting pseudo-orbit. With the Green operator we can switch it off in finite time, and then the shadowing orbit decays exponentially. We say that $p$ is \emph{exponentially homoclinic} if there are $C>0$ and $\tau\in(0,1)$ with $\norm{T^np}\le C\tau^{|n|}$ for all $n\in\Z$.

\begin{theoremB}
Let $T\in\B$ be invertible with the shadowing property, and let $t\in(0,1)$ be as above. Then every vector with bounded orbit is a limit of points $y$ such that, for some $C>0$ depending on $y$, $\norm{T^ny}\le Ct^{|n|}$ for all $n\in\Z$. In particular the exponentially homoclinic points are dense in the set of vectors with bounded orbit, and, if $T$ is not hyperbolic, $T$ has non-zero exponentially homoclinic points.
\end{theoremB}

For generalized hyperbolic operators the density of exponentially homoclinic points in $\Hom(T)$ was known (see~\cite[Cor.~5.4]{Mor}); the shadowing property is strictly weaker~\cite{PitGH}.

Along the way, we also obtain an answer to a question of Lee and Morales \cite[Question~11]{LM}.

\begin{introcor}{c.Lshadowing}
Every invertible operator with the shadowing property has the $L$-shadowing property.
\end{introcor}

This can also be read off from~\cite[Thm.~2.1, Prop.~3.2]{DP1} together with~\cite[Lemma~10]{LM}, but, as far as we know, it has not been stated explicitly. It has a pleasant consequence: the results of~\cite{LM} for $L$-shadowing now hold under the shadowing property alone. Together with Theorem~B, we get the following picture, where $\Omega(T)$ and $CR(T)$ denote the non-wandering set and the chain recurrent set of $T$.

\begin{introcor}{cor:consequences}
Let $T\in\B$ be invertible with the shadowing property. Then
\[
X=W^s+W^u ,
\]
and the following closed subspaces coincide: $\Omega(T)$, $CR(T)$, the closure of $\Hom(T)$, the closure of the set of exponentially homoclinic points, and the closure of the set of vectors with bounded orbit. Moreover, the restriction of $T$ to this subspace has the shadowing property, and the subspace is $\{0\}$ if and only if $T$ is hyperbolic.
\end{introcor}

\subsection*{Two pictures of the same orbits}
Finally, the two constructions meet. Theorem~A starts from fields of eigenvectors and produces homoclinic orbits, but its fields live near a point of the circle, and once they are cut off they can never give exponential decay. Theorem~B produces exponentially homoclinic orbits directly from the shadowing property, with no field in sight. The question is then which fields of eigenvectors correspond to exponentially homoclinic orbits, and whether the shadowing property produces them. The answer is that the right fields are the holomorphic ones on a whole annulus around $\T$, and that under the shadowing property every eigenvector with eigenvalue on $\T$ lies on one of them. For $\tau\in(0,1)$ let
\[
\mathcal A_\tau=\{\lambda\in\C:\ \tau<|\lambda|<1/\tau\}.
\]

\begin{theoremC}
Let $T\in\B$ be invertible and $\tau\in(0,1)$.
\begin{enumerate}[label=(\alph*)]
\item For $p\in X$ put
\[
F_p(\lambda)=\sum_{n\in\Z}\lambda^{-n}T^np .
\]
Then $p\mapsto F_p$ is a linear bijection between the set of vectors
\[
\Big\{p\in X:\ \limsup_{|n|\to\infty}\norm{T^np}^{1/|n|}\le\tau\Big\}
\]
and the set of holomorphic fields of eigenvectors $F\colon\mathcal A_\tau\to X$. Its inverse is
\[
F\longmapsto\frac1{2\pi}\int_0^{2\pi}F(e^{i\theta})\,d\theta .
\]
\item Suppose that $T$ has the shadowing property, and let $t$ be as in Theorem~B. Then $T-\lambda I$ is surjective for every $\lambda\in\mathcal A_t$. Moreover, for every eigenvector $v_0$ of $T$ with eigenvalue $\lambda_0\in\T$ there is a holomorphic map $F\colon\mathcal A_t\to X$ with
\[
TF(\lambda)=\lambda F(\lambda)\quad(\lambda\in\mathcal A_t)\qquad\text{and}\qquad F(\lambda_0)=v_0 .
\]
\end{enumerate}
\end{theoremC}

Part~(b) is an instance of a deep theorem of Leiterer on holomorphic liftings~\cite[Thm.~5.1]{Lei} (see Laursen--Neumann~\cite[Prop.~1.3]{LNglasgow}); here the lifting is explicit, it is given by the kernel of Dragi\v{c}evi\'c and Pituk, and it produces the exponentially homoclinic point
\[
p=v_0-C_1(v_0)+\lambda_0C_0(v_0),
\]
whose orbit is the sequence of Laurent coefficients of the field through $v_0$.

\subsection*{Average shadowing}
The averaging argument behind the surjectivity of $T-\lambda I$ is robust: it also works when the pseudo-orbits are only controlled on average, and not at every time.

There are two classical ways of measuring errors on average: the average shadowing property (ASP) of Blank~\cite{Bla} and the asymptotic average shadowing property (AASP) of Gu~\cite{Gu}. Both were studied for operators by Jiao, Wang and Li~\cite{JWL}. They showed that generalized hyperbolic operators, in particular hyperbolic ones, have both properties, and that both are equivalent to hyperbolicity in finite dimension. But in infinite dimension neither of them implies hyperbolicity.

Our last result says that, for invertible operators, they are just other faces of the shadowing property.

\begin{theoremD}
For an invertible $T\in\B$, the shadowing property, ASP and AASP are equivalent; here ASP and AASP may be taken in either of their two versions, one-sided or symmetric (see Section~\ref{s.average}). In particular, $T$ is hyperbolic if and only if it has ASP (or AASP) and no non-zero homoclinic points.
\end{theoremD}

\section{A Fourier approach to fields of eigenvectors}\label{s.fourier}

In this section we prove Theorem~A. Throughout, $T\in\B$ is invertible.

\subsection{Where fields of eigenvectors come from}
The local holomorphic fields that we need appear as soon as $T-\lambda_0I$ is surjective at an eigenvalue $\lambda_0$. The tool is a classical power series construction, due to Finch~\cite{Fin} and behind the local spectral theory of surjective operators (see~\cite{LN,Aie}).

\begin{lemma}[Local holomorphic lifting]\label{l.local}
Let $T\in\B$ and $\lambda_0\in\C$ be such that $T-\lambda_0I$ is surjective. Then there is $C>0$ such that, for every $y\in X$, there is a holomorphic map $g\colon\Delta\to X$ on the disc $\Delta=\{\lambda:\ |\lambda-\lambda_0|<1/C\}$ with
\[
(T-\lambda I)g(\lambda)=y\qquad(\lambda\in\Delta).
\]
\end{lemma}

\begin{proof}
By the open mapping theorem, there is $C>0$ such that every $w\in X$ has a preimage under $T-\lambda_0I$ of norm at most $C\norm{w}$. Fix $y\in X$.

\emph{Step 1: a sequence of successive preimages.} We claim that there are vectors $u_0,u_1,u_2,\dots$ in $X$ such that, for every $n\ge0$,
\begin{equation}\label{e.preimages}
\begin{gathered}
(T-\lambda_0I)u_0=y,\qquad (T-\lambda_0I)u_n=u_{n-1}\ \ (n\ge1),\\
\norm{u_n}\le C^{n+1}\norm{y}.
\end{gathered}
\end{equation}
We proceed by induction on $n$. For $n=0$, choose $u_0$ with $(T-\lambda_0I)u_0=y$ and $\norm{u_0}\le C\norm{y}$. Now suppose that $u_0,\dots,u_n$ have been chosen satisfying~\eqref{e.preimages}. Choose $u_{n+1}$ with $(T-\lambda_0I)u_{n+1}=u_n$ and $\norm{u_{n+1}}\le C\norm{u_n}$. By the induction hypothesis,
\[
\norm{u_{n+1}}\le C\cdot C^{n+1}\norm{y}=C^{n+2}\norm{y},
\]
so $u_0,\dots,u_{n+1}$ satisfy~\eqref{e.preimages}, and the claim follows. (These choices need not be linear in $y$, and we do not care.)

\emph{Step 2: the series converges.} For $\lambda\in\Delta$ we have $C|\lambda-\lambda_0|<1$, hence
\[
\sum_{n\ge0}\norm{(\lambda-\lambda_0)^nu_n}\le C\norm{y}\sum_{n\ge0}\big(C|\lambda-\lambda_0|\big)^n<\infty.
\]
So $g(\lambda)=\sum_{n\ge0}(\lambda-\lambda_0)^nu_n$ is a power series converging in norm on $\Delta$, and therefore $g$ is holomorphic on $\Delta$.

\emph{Step 3: $g$ solves the equation.} Let $g_N(\lambda)=\sum_{n=0}^N(\lambda-\lambda_0)^nu_n$ be the partial sums. We claim that
\begin{equation}\label{e.partial}
(T-\lambda I)g_N(\lambda)=y-(\lambda-\lambda_0)^{N+1}u_N\qquad(N\ge0).
\end{equation}
Again we use induction on $N$, together with the identity $T-\lambda I=(T-\lambda_0I)-(\lambda-\lambda_0)I$. For $N=0$,
\[
(T-\lambda I)u_0=(T-\lambda_0I)u_0-(\lambda-\lambda_0)u_0=y-(\lambda-\lambda_0)u_0.
\]
Suppose that~\eqref{e.partial} holds for $N$. Since $g_{N+1}=g_N+(\lambda-\lambda_0)^{N+1}u_{N+1}$ and $(T-\lambda_0I)u_{N+1}=u_N$,
\begin{align*}
(T-\lambda I)g_{N+1}(\lambda)
&=y-(\lambda-\lambda_0)^{N+1}u_N+(\lambda-\lambda_0)^{N+1}\big(u_N-(\lambda-\lambda_0)u_{N+1}\big)\\
&=y-(\lambda-\lambda_0)^{N+2}u_{N+1},
\end{align*}
which is~\eqref{e.partial} for $N+1$. Finally, for $\lambda\in\Delta$,
\[
\norm{(\lambda-\lambda_0)^{N+1}u_N}\le \norm{y}\big(C|\lambda-\lambda_0|\big)^{N+1}\to0\quad\text{as }N\to\infty,
\]
and $g_N(\lambda)\to g(\lambda)$. Since $T-\lambda I$ is bounded, letting $N\to\infty$ in~\eqref{e.partial} gives $(T-\lambda I)g(\lambda)=y$.
\end{proof}

\begin{corollary}[Finch]\label{c.localfield}
Let $\lambda_0\in\C$ be such that $T-\lambda_0I$ is surjective, and let $v_0\neq0$ with $Tv_0=\lambda_0v_0$. Then there is a holomorphic map $v\colon\Delta\to X$ on a disc $\Delta$ centred at $\lambda_0$ such that $Tv(\lambda)=\lambda v(\lambda)$ for every $\lambda\in\Delta$, and $v(\lambda_0)=v_0$. In particular, $T$ fails SVEP at $\lambda_0$.
\end{corollary}

\begin{proof}
Apply Lemma~\ref{l.local} with $y=v_0$, and put $v(\lambda)=v_0+(\lambda-\lambda_0)g(\lambda)$. Since $(T-\lambda I)v_0=(\lambda_0-\lambda)v_0$,
\[
(T-\lambda I)v(\lambda)=(\lambda_0-\lambda)v_0+(\lambda-\lambda_0)v_0=0. \qedhere
\]
\end{proof}

So the eigenvector $v_0$ does not live alone: it belongs to a holomorphic family of eigenvectors. If this family were defined on a whole annulus around $\T$, its Laurent coefficients would decay exponentially (Theorem~C(a)). But the disc $\Delta$ may be very small, so we only have a piece of the circle.

\subsection{Fourier synthesis}
For a continuous $f\colon\R/2\pi\Z\to X$ we define its Fourier coefficients by
\[
\hat f(m)=\frac1{2\pi}\int_0^{2\pi}e^{-im\theta}f(\theta)\,d\theta\qquad(m\in\Z),
\]
a Riemann integral of a continuous $X$-valued function. Since these integrals are limits of Riemann sums, bounded operators commute with them. The classical facts of Fourier analysis that we need remain true in this setting.

\begin{lemma}[Vector-valued Fourier analysis]\label{l.fourier}
Let $f\colon\R/2\pi\Z\to X$ be continuous.
\begin{enumerate}
\item[(a)] (Riemann--Lebesgue) $\hat f(m)\to0$ as $|m|\to\infty$.
\item[(b)] (Uniqueness) If $f\not\equiv0$, then $\hat f(m)\neq0$ for some $m$.
\item[(c)] (Regularity gives decay) If $f$ is $C^k$, then $\norm{\hat f(m)}\le\norm{f^{(k)}}_\infty|m|^{-k}$ for $m\neq0$.
\end{enumerate}
\end{lemma}

These are classical facts of Fourier analysis (see, for instance, Katznelson~\cite[Ch.~I]{Kat}). The usual proofs carry over to $X$-valued functions: (a) by approximating $f$ uniformly by step functions, (c) by integrating by parts, and (b) reduces to the scalar case by the Hahn--Banach theorem, since $\psi(\hat f(m))=\widehat{\psi\circ f}(m)$ for $\psi\in X^*$.

Now the superposition happens.

\begin{proposition}[Birth of homoclinic points]\label{p.synthesis}
Let $T\in\B$ be invertible and let $f\colon\R/2\pi\Z\to X$ be continuous, not identically zero, with $Tf(\theta)=e^{i\theta}f(\theta)$ for every $\theta$. Put $c_m=\hat f(m)$. Then $T^nc_m=c_{m-n}$ for all $n,m\in\Z$, and there is $m_0$ such that $p=c_{m_0}$ is a non-zero homoclinic point of $T$.
\end{proposition}

\begin{proof}
Since $T$ commutes with the integral and $Tf(\theta)=e^{i\theta}f(\theta)$,
\[
Tc_m=\frac1{2\pi}\int_0^{2\pi}e^{-im\theta}\,Tf(\theta)\,d\theta=\frac1{2\pi}\int_0^{2\pi}e^{-i(m-1)\theta}f(\theta)\,d\theta=c_{m-1}.
\]
Since $T$ is invertible, this also gives $T^{-1}c_{m-1}=c_m$, and by induction, forwards and backwards,
\[
T^nc_m=c_{m-n}\qquad(n,m\in\Z).
\]
By Lemma~\ref{l.fourier}(b) there is $m_0$ with $p=c_{m_0}\neq0$, and by Lemma~\ref{l.fourier}(a),
\[
T^np=c_{m_0-n}\longrightarrow0\qquad\text{as }n\to\pm\infty .
\]
So $p\in\Hom(T)$.
\end{proof}

In other words, the homoclinic orbit is a wave packet: a superposition of neutral eigenvectors whose phases interfere destructively in the future and in the past.

\subsection{Cutting off, and the proof of Theorem~A}
A holomorphic field of eigenvectors lives on a small disc, while Fourier synthesis needs a field on the whole circle. Here we make the trade: we give up holomorphy in exchange for a field defined on the whole circle. The key observation is that the eigenvector equation is pointwise, so it survives multiplication by a scalar function. Moreover, we may choose the scalar function as regular as a compactly supported function can be, and the regularity will be paid back as decay.

\begin{proof}[Proof of Theorem~A]
Let $\lambda_0\in\T$ be a point where $T$ fails SVEP, and fix $s>1$. So there are an open disc $\Delta$ centred at $\lambda_0$ and a holomorphic map $v\colon\Delta\to X$, not identically zero, with $Tv(\lambda)=\lambda v(\lambda)$ for $\lambda\in\Delta$.

\emph{Step 0: a point of the circle where the field does not vanish.} The set $\T\cap\Delta$ is an arc, so it has accumulation points in $\Delta$. If $v$ vanished on it, then $\psi\circ v$ would vanish on it for every $\psi\in X^*$, hence $\psi\circ v\equiv0$ on the connected set $\Delta$ by the identity theorem, and $v\equiv0$ by the Hahn--Banach theorem. So there is $\theta_0\in\R$ with $e^{i\theta_0}\in\Delta$ and $v(e^{i\theta_0})\neq0$. Since $v$ is continuous, we may fix $a\in(0,\pi)$ so small that
\[
e^{i\theta}\in\Delta\quad\text{and}\quad v(e^{i\theta})\neq0\qquad\text{for }|\theta-\theta_0|\le a .
\]

\emph{Step 1: a Gevrey bump.} For $s>1$ the series
\[
\zeta(s)=\sum_{j\ge1}j^{-s}
\]
converges (this is the Riemann zeta function at $s$; we only use that it is a finite positive number). Hence the numbers
\[
a_j=\frac{a}{\zeta(s)}\,(j+1)^{-s}\qquad(j\ge0)
\]
are positive, decrease, and have sum $\sum_{j\ge0}a_j=a$. By a classical construction (see~\cite[Thm.~1.3.5]{Hor}), there is $u\in C^\infty(\R)$ with
\[
\operatorname{supp}u\subset[0,a],\qquad\int_\R u=1,\qquad |u^{(k)}|\le\frac{2^k}{a_0a_1\cdots a_k}\quad(k\ge0).
\]
Moreover $u\ge0$, since it is obtained as the uniform limit of the convolutions $H_{a_0}*\cdots*H_{a_k}$, where $H_b=b^{-1}\mathbf 1_{[0,b]}$.
Since $a_0a_1\cdots a_k=\big(a/\zeta(s)\big)^{k+1}\big((k+1)!\big)^{-s}$ and $(k+1)^s\le2^{sk}$,
\[
|u^{(k)}|\le2^k\Big(\frac{\zeta(s)}{a}\Big)^{k+1}\big((k+1)!\big)^s\le A\,R^k(k!)^s\qquad(k\ge0),
\]
with
\[
A=\frac{\zeta(s)}{a}\qquad\text{and}\qquad R=\frac{2^{1+s}\zeta(s)}{a}.
\]
Put
\[
\varphi(\theta)=u\big(\theta-\theta_0+\tfrac a2\big),
\]
viewed as a function on $\R/2\pi\Z$. Then $\varphi\ge0$, $\varphi\not\equiv0$, $\operatorname{supp}\varphi\subset K:=[\theta_0-a/2,\theta_0+a/2]$, and $\varphi$ satisfies the same bounds as $u$.

\emph{Step 2: a smooth field of eigenvectors on the whole circle.} Put
\[
f(\theta)=\varphi(\theta)\,v(e^{i\theta})\quad(|\theta-\theta_0|<a),\qquad f(\theta)=0\quad\text{otherwise}.
\]
The open sets $\{|\theta-\theta_0|<a\}$ and $\{|\theta-\theta_0|>a/2\}$ cover the circle. On the first one $f$ is $C^\infty$, because $\varphi$ and $\theta\mapsto v(e^{i\theta})$ are; on the second one $f$ vanishes identically, since $\operatorname{supp}\varphi\subset K$. So $f\colon\R/2\pi\Z\to X$ is $C^\infty$. Since the eigenvector equation is pointwise and $\varphi$ is scalar,
\[
Tf(\theta)=e^{i\theta}f(\theta)\qquad\text{for every }\theta,
\]
and $f\not\equiv0$, since $\varphi\not\equiv0$ and $v(e^{i\theta})\neq0$ on $K$. By Proposition~\ref{p.synthesis}, the Fourier coefficients $c_m=\hat f(m)$ satisfy $T^nc_m=c_{m-n}$, and some $p=c_{m_0}$ is a non-zero homoclinic point. Already at this stage, Lemma~\ref{l.fourier}(c) shows that $\norm{T^np}=\norm{c_{m_0-n}}$ decays faster than any power of $|n|$. It remains to measure the regularity of $f$ more precisely.

\emph{Step 3: the field is Gevrey.} The map $g(\theta)=v(e^{i\theta})$ extends holomorphically to the open set $\{\theta\in\C:\ e^{i\theta}\in\Delta\}$, which contains the compact set $K$. So there is $\rho>0$ such that the closed $\rho$-neighbourhood $K_\rho$ of $K$ in $\C$ is contained in it, and we put $V=\max_{K_\rho}\norm g$. The Cauchy estimates, which hold for vector-valued holomorphic functions with the same proof, give
\[
\norm{g^{(j)}(\theta)}\le V\,j!\,\rho^{-j}\qquad(\theta\in K,\ j\ge0).
\]
By the Leibniz rule, for $\theta\in K$,
\begin{align*}
\norm{f^{(k)}(\theta)}&\le\sum_{j=0}^k\binom kj\,A R^{k-j}\big((k-j)!\big)^s\,V\,j!\,\rho^{-j}\\
&\le AV\,(k!)^s\sum_{j=0}^k\binom kj R^{k-j}\rho^{-j}=AV\,Q^k(k!)^s,
\end{align*}
where $Q=R+\rho^{-1}$; we used $((k-j)!)^s\,j!\le((k-j)!\,j!)^s\le(k!)^s$. Since $f$ vanishes outside $K$, we get $\norm{f^{(k)}}_\infty\le AV\,Q^k(k!)^s$ for all $k\ge0$.

\emph{Step 4: optimizing the number of derivatives.} For $m\neq0$, Lemma~\ref{l.fourier}(c) and $k!\le k^k$ (with $0^0=1$) give, for every $k\ge0$,
\[
\norm{c_m}\le\frac{AV\,Q^k(k!)^s}{|m|^k}\le AV\Big(\frac{Qk^s}{|m|}\Big)^k .
\]
Choose $k=\lfloor\omega\rfloor$, where $\omega=(|m|/(eQ))^{1/s}$. Then $Qk^s/|m|\le e^{-1}$, so $\norm{c_m}\le AV\,e^{-k}\le eAV\,e^{-\omega}$. Hence, with $\gamma=(eQ)^{-1/s}$,
\[
\norm{c_m}\le eAV\exp\big(-\gamma\,|m|^{1/s}\big)\qquad(m\in\Z),
\]
where the case $m=0$ follows from $\norm{c_0}\le\norm f_\infty\le AV$.

\emph{Step 5: conclusion.} Recall that $p=c_{m_0}\neq0$ and $T^np=c_{m_0-n}$. Since $1/s<1$, the function $x\mapsto x^{1/s}$ is subadditive on $[0,\infty)$, so $|n|^{1/s}\le|m_0-n|^{1/s}+|m_0|^{1/s}$, and
\begin{align*}
\norm{T^np}&\le eAV\exp\big(-\gamma\,|m_0-n|^{1/s}\big)\\
&\le eAV\,e^{\gamma|m_0|^{1/s}}\exp\big(-\gamma\,|n|^{1/s}\big)\qquad(n\in\Z).\qedhere
\end{align*}
\end{proof}

\begin{remark}\label{r.noexp}
The duality between regularity and decay also tells us what a cut-off can and cannot do. It cannot give exponential decay: the orbit of $p$ is exactly the sequence $(c_{m_0-n})_n$, so if $\norm{T^np}$ decayed exponentially, so would all the Fourier coefficients $c_m$ of $f$. Then the series $F(\lambda)=\sum_mc_m\lambda^m$ would converge absolutely and locally uniformly on an annulus around $\T$, and $F$ would be holomorphic there. By uniform convergence on $\T$, the Fourier coefficients of $\theta\mapsto F(e^{i\theta})$ are the $c_m$, so $F(e^{i\theta})=f(\theta)$ by Lemma~\ref{l.fourier}(b), applied to the difference. But $f$ vanishes on an arc, so $\psi\circ F$ vanishes on it for every $\psi\in X^*$, hence everywhere by the identity theorem, and $f\equiv0$ by the Hahn--Banach theorem, a contradiction. So, by elementary means, the decay can be pushed as close to exponential as we wish, but not all the way. Exponential decay needs a field of eigenvectors which is holomorphic on a whole annulus around $\T$ (Theorem~C).
\end{remark}

\subsection{Back to shadowing}
We now show that, for operators with the shadowing property, Theorem~A applies as soon as $T$ is not hyperbolic. The only input is that $T-\lambda I$ is surjective for $\lambda\in\T$, which is the easy half of~\cite[Thm.~2.2]{DP1}. We give the elementary argument, which follows~\cite[Prop.~4.6]{MNST}: averaging a bounded solution of a forced equation produces an approximate preimage.

\begin{lemma}[Shadowing gives bounded solutions]\label{l.bounded}
Let $T\in\B$ be invertible with the shadowing property. There is $D>0$ such that, for every bounded sequence $(z_n)_{n\ge0}$, there is a sequence $(x_n)_{n\ge0}$ with
\[
x_{n+1}=Tx_n+z_n\quad(n\ge0)\qquad\text{and}\qquad\sup_n\norm{x_n}\le D\sup_n\norm{z_n}.
\]
\end{lemma}

\begin{proof}
Let $\delta$ correspond to $\varepsilon=1$ in the definition of shadowing, put $D=1/\delta$, and let $\kappa=\sup_n\norm{z_n}$, which we may assume positive. We rescale the forcing so that it becomes a small error, and define
\[
y_n=0\quad(n\le0),\qquad y_{n+1}=Ty_n+\frac\delta\kappa\,z_n\quad(n\ge0).
\]
Then $\norm{y_{n+1}-Ty_n}\le\delta$ for all $n\in\Z$, so $(y_n)_{n\in\Z}$ is a $\delta$-pseudo-orbit, and there is $q\in X$ with
\[
\norm{y_n-T^nq}\le1\qquad(n\in\Z).
\]
The difference $x'_n=y_n-T^nq$ satisfies
\[
x'_{n+1}=Tx'_n+\frac\delta\kappa\,z_n\quad(n\ge0)\qquad\text{and}\qquad\norm{x'_n}\le1 .
\]
Undoing the rescaling, $x_n=(\kappa/\delta)\,x'_n$ solves $x_{n+1}=Tx_n+z_n$ and $\norm{x_n}\le\kappa/\delta=D\sup_n\norm{z_n}$.
\end{proof}

\begin{lemma}[Averaging]\label{l.average}
Let $\lambda\in\T$, $y\in X$ and integers $L_0<L_1$, and let $(u_n)_{L_0\le n\le L_1}$ and $(e_n)_{L_0\le n<L_1}$ be vectors of $X$ with
\[
u_{n+1}=\lambda^{-1}Tu_n+y+e_n\qquad(L_0\le n<L_1).
\]
Put $\ell=L_1-L_0$. Then the average
\[
a=-\lambda^{-1}\,\frac1\ell\sum_{n=L_0}^{L_1-1}u_n
\]
satisfies
\[
(T-\lambda I)a=y+\frac1\ell\sum_{n=L_0}^{L_1-1}e_n-\frac{u_{L_1}-u_{L_0}}\ell .
\]
\end{lemma}

\begin{proof}
Summing the recursion over $L_0\le n<L_1$ gives
\[
u_{L_1}-u_{L_0}=(\lambda^{-1}T-I)\sum_{n=L_0}^{L_1-1}u_n+\ell y+\sum_{n=L_0}^{L_1-1}e_n .
\]
Since $\lambda^{-1}T-I=\lambda^{-1}(T-\lambda I)$, the first term on the right is $-\ell\,(T-\lambda I)a$, and dividing by $\ell$ we are done.
\end{proof}

The average makes the term $\ell y$ appear, and it dominates the boundary terms $u_{L_1}-u_{L_0}$ as soon as these grow slower than $\ell$. To pass from approximate to exact preimages we use the Banach step of the open mapping theorem.

\begin{lemma}\label{l.banach}
Let $P\in\B$ and $D>0$ be such that $\overline{P(B_D)}\supset B_1$, where $B_\rho=\{x:\ \norm x\le\rho\}$. Then $P(B_{2D})\supset B_1$.
\end{lemma}

\begin{proof}
Let $\norm y\le1$. By homogeneity, $\overline{P(B_{\rho D})}\supset B_\rho$ for all $\rho>0$. Choose $b_1\in B_D$ with $\norm{y-Pb_1}\le1/2$, then $b_2\in B_{D/2}$ with $\norm{y-Pb_1-Pb_2}\le1/4$, and inductively $b_k\in B_{2^{1-k}D}$ with
\[
\norm{y-P(b_1+\dots+b_k)}\le2^{-k}.
\]
Then $b=\sum_kb_k$ converges, $\norm b\le2D$ and $Pb=y$.
\end{proof}

\begin{proposition}\label{p.surj}
Let $T\in\B$ be invertible with the shadowing property, and let $D$ be as in Lemma~\ref{l.bounded}. Then $T-\lambda I$ is surjective for every $\lambda\in\T$, and every $y\in X$ has a preimage of norm at most $2D\norm y$.
\end{proposition}

\begin{proof}
Fix $\lambda\in\T$ and $y\in X$ with $\norm y\le1$. We force the equation with a rotating copy of $y$: Lemma~\ref{l.bounded}, applied to $z_n=\lambda^{n+1}y$, gives $(x_n)_{n\ge0}$ with
\[
x_{n+1}=Tx_n+\lambda^{n+1}y\qquad\text{and}\qquad\norm{x_n}\le D\qquad(n\ge0).
\]
Undoing the rotation, $u_n=\lambda^{-n}x_n$ satisfies
\[
u_{n+1}=\lambda^{-n-1}\big(Tx_n+\lambda^{n+1}y\big)=\lambda^{-1}Tu_n+y,\qquad\norm{u_n}\le D .
\]
Now we average. By Lemma~\ref{l.average} with $L_0=0$, $L_1=N$ and $e_n=0$, the vector $a=-\lambda^{-1}\frac1N\sum_{n=0}^{N-1}u_n$ satisfies
\[
\norm a\le D\qquad\text{and}\qquad\norm{(T-\lambda I)a-y}=\frac{\norm{u_N-u_0}}N\le\frac{2D}N .
\]
Since $N$ is arbitrary,
\[
\overline{(T-\lambda I)(B_D)}\supset B_1 ,
\]
and Lemma~\ref{l.banach} concludes.
\end{proof}

Putting everything together, the shadowing property produces the eigenvalues on $\T$ that Theorem~A needs, and we get the homoclinic points of Theorem~\ref{thm:DP} by Fourier synthesis.

\begin{corollary}\label{c.constructive}
Let $T\in\B$ be invertible with the shadowing property. If $T$ is not hyperbolic, then there are $\lambda_0\in\T$ and $v_0\neq0$ with $Tv_0=\lambda_0v_0$ and $T-\lambda_0I$ surjective; $T$ fails SVEP at $\lambda_0$; and, for every $s>1$, $T$ has non-zero homoclinic points $p$ with $\norm{T^np}\le C\exp(-\gamma|n|^{1/s})$, given by the construction of Theorem~A. In particular, this gives a second proof of Theorem~\ref{thm:DP}, in which the homoclinic points are written down.
\end{corollary}

\begin{proof}
Since $T$ is not hyperbolic, there is $\lambda_0\in\sigma(T)\cap\T$. By Proposition~\ref{p.surj}, $T-\lambda_0I$ is surjective. If it were also injective, it would be a bounded bijection, hence invertible by the open mapping theorem, contradicting $\lambda_0\in\sigma(T)$. So there is $v_0\neq0$ with $Tv_0=\lambda_0v_0$. By Corollary~\ref{c.localfield}, $T$ fails SVEP at $\lambda_0$, and Theorem~A applies.

For Theorem~\ref{thm:DP}: if $T$ is hyperbolic, then it has the shadowing property (this is classical, see for instance~\cite{BCDMP}) and $\Hom(T)=\{0\}$, as observed in the introduction. Conversely, if $T$ has the shadowing property and is not hyperbolic, we have just exhibited non-zero homoclinic points.
\end{proof}

Here ``written down'' means that $p$ is given by a formula, a Fourier coefficient of an explicit field; the choices of $\lambda_0$ and of the preimages in Lemma~\ref{l.local} are not effective. This is the same eigenvalue as in~\cite[Thm.~2.10]{DP1}. In fact much more is true: the eigenvalue $\lambda_0$ can be any point of the circle.

\begin{corollary}[Bernardes--Bonilla]\label{c.alleigen}
Let $T\in\B$ be invertible with the shadowing property, and not hyperbolic. Then every $\lambda\in\T$ is an eigenvalue of $T$, $T-\lambda I$ is surjective, and $T$ fails SVEP at $\lambda$.
\end{corollary}

\begin{proof}
By Proposition~\ref{p.surj}, $T-\lambda I$ is surjective for every $\lambda\in\T$. So $\T$ is the disjoint union of
\[
\begin{aligned}
U&=\{\lambda\in\T:\ T-\lambda I\text{ is invertible}\},\\
V&=\{\lambda\in\T:\ T-\lambda I\text{ is not injective}\}.
\end{aligned}
\]
The set $U$ is open in $\T$, since the resolvent set is open. The set $V$ is open too: if $\lambda_1\in V$ and $v_1\neq0$ is an eigenvector for $\lambda_1$, then, since $T-\lambda_1I$ is surjective, Corollary~\ref{c.localfield} gives a holomorphic field of eigenvectors $v$ on a disc centred at $\lambda_1$ with $v(\lambda_1)=v_1$, and by continuity $v(\lambda)\neq0$, so $\lambda\in V$, for $\lambda$ close to $\lambda_1$. Since $T$ is not hyperbolic, $U\neq\T$, so $V\neq\emptyset$. As $\T$ is connected, $V=\T$. The last assertion is Corollary~\ref{c.localfield}. In fact the proof gives more: each $\lambda_1\in\T$ has a neighbourhood in $\C$ formed by eigenvalues.
\end{proof}

This is the invertible case of~\cite[Thm.~18, Cor.~19]{BB}, which is stated there for the positive shadowing property of an arbitrary $T\in\B$; the proof above works in that setting too, with~\cite[Thm.~2.4]{DP1} in place of Proposition~\ref{p.surj}. Both proofs use Finch's lemma for the failure of SVEP; they differ in how they show that every point of $\T$ is an eigenvalue: Bernardes and Bonilla use the inclusion $\partial\sigma(T)\subset\sigma_s(T)$, $\sigma_s$ being the surjective spectrum, while here it comes from connectedness and the local lifting of Lemma~\ref{l.local}.

\section{The Green operator and exponentially homoclinic points}\label{s.green}

In this section we prove Theorem~B. Let $T\in\B$ be invertible with the shadowing property.

The idea is that shadowing a pseudo-orbit is the same as solving a linear equation, and that the shadowing error is the size of the solution. For a sequence $x=(x_n)_{n\in\Z}$ of vectors of $X$ put
\[
(\Per x)_n=x_{n+1}-Tx_n .
\]
This \emph{Perron operator} $\Per$ is bounded on $\ell^\infty(\Z;X)$ and on $c_0(\Z;X)$, with $\norm \Per\le1+\norm T$.

\begin{lemma}[The basic correspondence]\label{lem:corresp}
Let $(y_n)_{n\in\Z}$ be a sequence in $X$ and put $z_n=y_{n+1}-Ty_n$. If $x$ solves $\Per x=z$, then $p=y_0-x_0$ satisfies
\[
y_n-T^np=x_n\qquad\text{for all }n\in\Z.
\]
Conversely, every sequence $z$ is of this form: the sequence defined by
\[
y_0=0,\qquad y_{n+1}=Ty_n+z_n\ \ (n\ge0),\qquad y_n=T^{-1}(y_{n+1}-z_n)\ \ (n<0),
\]
satisfies $y_{n+1}-Ty_n=z_n$ for all $n\in\Z$.
\end{lemma}

\begin{proof}
Put $w=y-x$. Then $\Per w=\Per y-\Per x=z-z=0$, that is, $w_{n+1}=Tw_n$ for all $n$. By induction forwards, and backwards using that $T$ is invertible, $w_n=T^nw_0$ for all $n\in\Z$. Since $w_0=p$, we get $y_n-T^np=x_n$. The converse is immediate from the definition of $y$.
\end{proof}

So solving $\Per x=z$ with $x$ ``small'' (bounded, null\dots) is the same as shadowing $y$ by an orbit with an error that is ``small'' in the same sense. In particular, $T$ has the shadowing property if and only if $\Per$ is onto $\ell^\infty(\Z;X)$, as observed by Pilyugin (see~\cite[Prop.~3.1]{DP1}), and $\Hom(T)=\{0\}$ if and only if $\Per$ is injective on $c_0(\Z;X)$, since the kernel of $\Per$ on $c_0(\Z;X)$ is $\{(T^np)_n:\ p\in\Hom(T)\}$.

For a hyperbolic operator, the equation $\Per x=z$ is solved by the Green function of the splitting: one sums the contributions of the past along the stable direction and those of the future along the unstable one. An operator with the shadowing property need not have a splitting, but Dragi\v{c}evi\'c and Pituk constructed a nonlinear substitute for its Green function.

\begin{theorem}[Dragi\v{c}evi\'c--Pituk {\cite[proof of Thm.~2.5]{DP1}}]\label{thm:kernel}
Let $T\in\B$ be invertible with the shadowing property. Then there are $t\in(0,1)$, $M>0$ and maps $C_n\colon X\to X$, $n\in\Z$, which satisfy
\begin{gather*}
\norm{C_n(v)}\le Mt^{|n|}\norm v\qquad(v\in X,\ n\in\Z),\\
C_1-TC_0=I,\qquad C_{n+1}-TC_n=0\quad(n\neq0).
\end{gather*}
\end{theorem}

In~\cite{DP1} these maps are built, from the surjectivity of $\Per$ on $\ell^\infty(\Z;X)$, through a right inverse of a weighted perturbation of $\Per$; there they are moreover continuous and complex-homogeneous, but we will not need this. In other words, for each $v$ the sequence $(C_n(v))_n$ solves $\Per x=z$ for the single impulse $z_0=v$, $z_n=0$ ($n\neq0$), and it decays exponentially in both directions. Notice that $B=C_1$ satisfies $T^nB=C_{n+1}$ and $T^{-n}(I-B)=-C_{1-n}$ for $n\ge1$, so $B$ is a generalized pseudo-hyperbolic map in the sense of~\cite{DP2}; we will not need this.

Since $\Per$ is linear, we can superpose impulses. For a bounded sequence $z=(z_n)_{n\in\Z}$ define
\begin{equation}\label{eq:green}
(Gz)_n=\sum_{m\in\Z}C_{n-m}(z_m)\qquad(n\in\Z).
\end{equation}
This is the operator $R$ of~\cite[(4.26)]{DP1}. It need not be linear.

\begin{proposition}[The Green operator]\label{prop:green}
Let $z\in\ell^\infty(\Z;X)$. Then:
\begin{enumerate}[label=(\alph*)]
\item the series in~\eqref{eq:green} converges absolutely, and
\begin{equation}\label{eq:greenbound}
\norm{(Gz)_n}\le M\sum_{m\in\Z}t^{|n-m|}\norm{z_m} ;
\end{equation}
\item $Gz$ solves $(Gz)_{n+1}=T(Gz)_n+z_n$ for all $n\in\Z$, that is, $\Per(Gz)=z$;
\item $\norm{Gz}_\infty\le M\,\frac{1+t}{1-t}\,\norm z_\infty$;
\item if $z\in c_0(\Z;X)$, then $Gz\in c_0(\Z;X)$;
\item if $z_m=0$ for $|m|>J$, then
\[
\norm{(Gz)_n}\le M(2J+1)\norm z_\infty\,t^{|n|-J}\qquad\text{for }|n|>J .
\]
\end{enumerate}
\end{proposition}

\begin{proof}
(a) is immediate from $\norm{C_k(v)}\le Mt^{|k|}\norm v$, since $\sum_kt^{|k|}<\infty$.

(b) Since $T$ is bounded and linear and the series converge absolutely, we may apply $T$ termwise:
\[
(Gz)_{n+1}-T(Gz)_n=\sum_{m\in\Z}\big(C_{n+1-m}-TC_{n-m}\big)(z_m)=z_n ,
\]
because $C_{k+1}-TC_k$ is the identity for $k=0$, that is $m=n$, and vanishes otherwise.

(c) From~\eqref{eq:greenbound}: $\norm{(Gz)_n}\le M\norm z_\infty\sum_{k\in\Z}t^{|k|}=M\frac{1+t}{1-t}\norm z_\infty$.

(d) Changing the index of summation to $k=n-m$, we can write~\eqref{eq:greenbound} as
\[
\norm{(Gz)_n}\le M\sum_{k\in\Z}t^{|k|}\norm{z_{n-k}} .
\]
For each fixed $k$, the term $t^{|k|}\norm{z_{n-k}}$ tends to $0$ as $|n|\to\infty$, since $z\in c_0(\Z;X)$, and it is dominated by
\[
t^{|k|}\norm{z_{n-k}}\le t^{|k|}\norm z_\infty ,
\]
which is summable in $k$. By dominated convergence (for series), $(Gz)_n\to0$ as $|n|\to\infty$.

(e) Since $C_k(0)=0$ by the bound in Theorem~\ref{thm:kernel}, only the indices $|m|\le J$ contribute to~\eqref{eq:green}, so
\[
(Gz)_n=\sum_{|m|\le J}C_{n-m}(z_m).
\]
For $|n|>J$ and $|m|\le J$ we have $|n-m|\ge|n|-J$, hence $t^{|n-m|}\le t^{|n|-J}$, and~\eqref{eq:greenbound} gives
\[
\norm{(Gz)_n}\le M\sum_{|m|\le J}t^{|n|-J}\norm{z_m}\le M(2J+1)\norm z_\infty\,t^{|n|-J}.\qedhere
\]
\end{proof}

Our first application concerns a notion introduced by Lee and Morales in~\cite{LM}. An invertible $T$ has the \emph{$L$-shadowing property} if for every $\varepsilon>0$ there is $\delta>0$ such that every $\delta$-pseudo-orbit $(y_n)$ with
\[
\norm{y_{n+1}-Ty_n}\to0\quad\text{as }|n|\to\infty
\]
is $\varepsilon$-shadowed by some $p$ with, in addition, $\norm{y_n-T^np}\to0$ as $|n|\to\infty$. Lee and Morales asked whether the shadowing property implies it~\cite[Question~11]{LM}.

\begin{corollary}\label{c.Lshadowing}
Every invertible operator with the shadowing property has the $L$-shadowing property.
\end{corollary}

\begin{proof}
Let $\varepsilon>0$ and put
\[
\delta=\frac{\varepsilon(1-t)}{M(1+t)} .
\]
Let $(y_n)$ be a $\delta$-pseudo-orbit whose errors
\[
z_n=y_{n+1}-Ty_n
\]
tend to $0$ as $|n|\to\infty$. Then $z\in c_0(\Z;X)$ and $\norm z_\infty\le\delta$. Let $x=Gz$. By Proposition~\ref{prop:green},
\[
\Per x=z,\qquad x\in c_0(\Z;X)\qquad\text{and}\qquad\norm x_\infty\le M\,\frac{1+t}{1-t}\,\delta=\varepsilon .
\]
By Lemma~\ref{lem:corresp}, the point $p=y_0-x_0$ satisfies
\[
y_n-T^np=x_n\qquad(n\in\Z).
\]
So $\norm{y_n-T^np}\le\varepsilon$ for all $n$, and $\norm{y_n-T^np}\to0$ as $|n|\to\infty$.
\end{proof}

This can also be read off from the literature: by~\cite[Thm.~2.1, Prop.~3.2]{DP1}, the shadowing property is equivalent to the surjectivity of $\Per$ on $c_0(\Z;X)$ (limit shadowing), and by~\cite[Lemma~10]{LM} and the open mapping theorem this is equivalent to $L$-shadowing. In this language, Corollary~\ref{c.Lshadowing} says that if $\Per$ is onto $\ell^\infty(\Z;X)$ then $\Per$ is onto $c_0(\Z;X)$, which is the form in which Lee and Morales state their question. With~\cite[Thm.~7]{LM}, it gives yet another proof of Theorem~\ref{thm:DP}. (Lee and Morales use strict inequalities in the definitions of shadowing and $L$-shadowing; the two versions are equivalent, by shrinking $\varepsilon$ and $\delta$.)

\subsection{Density of exponentially homoclinic points}
Besides the homoclinic points, two other sets of vectors play a role. The set of vectors with bounded orbit is
\[
\Ec=\{x\in X:\ \sup_{n\in\Z}\norm{T^nx}<\infty\},
\]
and the subspace $\Hexp(T)$ of exponentially homoclinic points consists of those $p$ for which there are $C>0$ and $\tau\in(0,1)$ with $\norm{T^np}\le C\tau^{|n|}$ for all $n\in\Z$. Clearly
\[
\Hexp(T)\subset\Hom(T)\subset\Ec .
\]
Lee and Morales proved~\cite[Lemma~12]{LM} that $L$-shadowing implies $\Ec\subset\overline{\Hom(T)}$. Their proof approximates a bounded orbit by a pseudo-orbit that is ``switched off'' slowly in the past and in the future, and shadows it. With the Green operator one can switch it off in \emph{finite time}, and then the shadowing orbit decays exponentially. This is Theorem~B, which we restate with its constants.

\begin{theorem}[Theorem~B]\label{thm:B}
Let $T\in\B$ be invertible with the shadowing property, and let $t,M$ be as in Theorem~\ref{thm:kernel}.
\begin{enumerate}[label=(\alph*)]
\item For $x\in\Ec$ and $\eta\in(0,1]$ there are $y\in X$ and $C>0$ (depending on $x$ and $\eta$) with
\[
\norm{y-x}\le M\,\frac{1+t}{1-t}\,\eta\,\sup_n\norm{T^nx}\qquad\text{and}\qquad\norm{T^ny}\le C\,t^{|n|}\ \ (n\in\Z).
\]
Consequently $\overline{\Hexp(T)}=\overline{\Hom(T)}=\overline{\Ec}$.
\item If $T$ is not hyperbolic, there are $p\neq0$ and $C>0$ with $\norm{T^np}\le C\,t^{|n|}$ for all $n\in\Z$.
\end{enumerate}
\end{theorem}

\begin{proof}
(a) Put
\[
b_x=\sup_{n\in\Z}\norm{T^nx}\qquad\text{and}\qquad\beta_m=\max\big(0,1-|m|\eta\big)\quad(m\in\Z).
\]
This tent function satisfies
\[
\beta_0=1,\qquad|\beta_{m+1}-\beta_m|\le\eta,\qquad\beta_m=0\ \text{ for }|m|\ge1/\eta .
\]
\begin{enumerate}[label=(\arabic*)]
\item \emph{A pseudo-orbit switched off in finite time.} Put $\xi_m=\beta_mT^mx$. Then
\[
z_m:=\xi_{m+1}-T\xi_m=(\beta_{m+1}-\beta_m)\,T^{m+1}x ,
\]
so that
\[
\norm z_\infty\le\eta b_x\qquad\text{and}\qquad z_m=0\ \text{ for }|m|>J:=\lceil1/\eta\rceil+1 .
\]
\item \emph{Correct it.} Let $w=Gz$. By Proposition~\ref{prop:green},
\[
\Per w=z\qquad\text{and}\qquad\norm w_\infty\le M\,\frac{1+t}{1-t}\,\eta b_x .
\]
By Lemma~\ref{lem:corresp}, $y=\xi_0-w_0=x-w_0$ satisfies
\[
T^ny=\xi_n-w_n\qquad(n\in\Z).
\]
\item \emph{Estimates.} First,
\[
\norm{y-x}=\norm{w_0}\le M\,\frac{1+t}{1-t}\,\eta b_x .
\]
For $|n|>J$ we have $\xi_n=0$, so, by Proposition~\ref{prop:green}(e),
\[
\norm{T^ny}=\norm{w_n}\le M(2J+1)\,\eta b_x\,t^{|n|-J}.
\]
For the finitely many remaining $n$ the bound is trivial, and we get $\norm{T^ny}\le C\,t^{|n|}$ for all $n$.
\end{enumerate}
Letting $\eta\to0$ gives $\Ec\subset\overline{\Hexp(T)}$. Since
\[
\Hexp(T)\subset\Hom(T)\subset\Ec\subset\overline{\Hexp(T)},
\]
the three closures coincide.

(b) By Corollary~\ref{c.constructive} there are $\lambda_0\in\T$ and $v_0\neq0$ with $Tv_0=\lambda_0v_0$. Then $\norm{T^nv_0}=\norm{v_0}$ for all $n$, so $v_0\in\Ec$. Apply (a) to $x=v_0$, with $\eta$ so small that
\[
M\,\frac{1+t}{1-t}\,\eta<1 .
\]
We get a point $p$ (the $y$ of (a)) with $\norm{p-v_0}<\norm{v_0}$, hence $p\neq0$, and $\norm{T^np}\le C\,t^{|n|}$ for all $n\in\Z$.
\end{proof}

Recall that $\Omega(T)$ denotes the non-wandering set and $CR(T)$ the chain recurrent set of $T$.

\begin{corollary}\label{cor:consequences}
Let $T$ be invertible with the shadowing property. Then $X=W^s+W^u$, $\Omega(T)=CR(T)=\overline{\Hom(T)}=\overline{\Hexp(T)}=\overline{\Ec}$, and $T$ restricted to this closed subspace has the shadowing property. These subspaces are $\{0\}$ if and only if $T$ is hyperbolic.
\end{corollary}

\begin{proof}
The decomposition $X=W^s+W^u$, the first two identities and the shadowing of the restriction are~\cite[Thm.~6]{LM} (see~\cite[(2)]{LM}), which applies by Corollary~\ref{c.Lshadowing}. The others are Theorem~\ref{thm:B}(a), and the last sentence is Theorem~\ref{thm:B}(b) together with Theorem~\ref{thm:DP}.
\end{proof}

For generalized hyperbolic operators, these identities were known~\cite{CGP} (see also~\cite[(2)]{LM}).

\section{Two pictures of the same orbits}\label{s.annulus}

In this section we prove Theorem~C. Recall that $\mathcal A_\tau=\{\lambda\in\C:\ \tau<|\lambda|<1/\tau\}$ for $\tau\in(0,1)$, and put
\[
\Hom_\tau(T)=\Big\{p\in X:\ \limsup_{|n|\to\infty}\norm{T^np}^{1/|n|}\le\tau\Big\},
\]
so that $\Hexp(T)=\bigcup_{\tau<1}\Hom_\tau(T)$.

\begin{proof}[Proof of Theorem~C(a)]
\emph{From orbits to fields.} Let $p\in\Hom_\tau(T)$, and let $K\subset\mathcal A_\tau$ be compact, so that $\rho_1\le|\lambda|\le\rho_2$ on $K$ for some $\tau<\rho_1\le\rho_2<1/\tau$. Choose $\tau'\in(\tau,1)$ with $\tau'<\rho_1$ and $\tau'\rho_2<1$. By the definition of $\Hom_\tau(T)$, there is $C>0$ with $\norm{T^np}\le C\tau'^{|n|}$ for all $n$. So, on $K$, the terms of
\[
F_p(\lambda)=\sum_{n\in\Z}\lambda^{-n}\,T^np
\]
are bounded by $C(\tau'/\rho_1)^n$ for $n\ge0$ and by $C(\tau'\rho_2)^{|n|}$ for $n<0$. Hence the series converges absolutely and uniformly on $K$, and $F_p\colon\mathcal A_\tau\to X$ is holomorphic. Moreover
\[
TF_p(\lambda)=\sum_{n\in\Z}\lambda^{-n}\,T^{n+1}p=\lambda\sum_{n\in\Z}\lambda^{-(n+1)}\,T^{n+1}p=\lambda F_p(\lambda)\qquad(\lambda\in\mathcal A_\tau).
\]
Writing $F_p(\lambda)=\sum_m\lambda^m\,T^{-m}p$, the Laurent coefficients of $F_p$ are the points $T^{-m}p$ of the orbit of $p$; in particular its coefficient of order $0$ is $p$.

\emph{From fields to orbits.} Let $F\colon\mathcal A_\tau\to X$ be holomorphic with $TF(\lambda)=\lambda F(\lambda)$, and let $F(\lambda)=\sum_mc_m\lambda^m$ be its Laurent expansion, with
\[
c_m=\frac1{2\pi i}\oint_{|\lambda|=\rho}F(\lambda)\,\lambda^{-m-1}\,d\lambda\qquad(m\in\Z),
\]
for any $\rho\in(\tau,1/\tau)$. Since $T$ commutes with the integral,
\[
Tc_m=\frac1{2\pi i}\oint_{|\lambda|=\rho}\lambda F(\lambda)\,\lambda^{-m-1}\,d\lambda=c_{m-1},
\]
so $c_m=T^{-m}c_0$ for all $m\in\Z$. The Cauchy estimates give
\[
\norm{c_m}\le\rho^{-m}\max_{|\lambda|=\rho}\norm{F(\lambda)}\qquad(m\in\Z,\ \tau<\rho<1/\tau).
\]
Fixing $\rho$, letting $m\to+\infty$ and then $\rho\to1/\tau$, and similarly letting $m\to-\infty$ and then $\rho\to\tau$, we get
\[
\limsup_{|m|\to\infty}\norm{c_m}^{1/|m|}\le\tau ,
\]
that is, $p=c_0\in\Hom_\tau(T)$, and $F=F_p$. Since $c_0=\frac1{2\pi}\int_0^{2\pi}F(e^{i\theta})\,d\theta$, the two maps are inverse to each other, and they are clearly linear.
\end{proof}

So the Fourier coefficients of a global holomorphic field of eigenvectors form an exponentially homoclinic orbit, and every such orbit arises in this way. This is the counterpart of Remark~\ref{r.noexp}: the cut-off fields of Section~\ref{s.fourier} are never holomorphic, and their orbits are never exponentially decaying.

Part~(b) says that, under the shadowing property, the eigenvectors with eigenvalue on $\T$ are never alone: each of them lies on a global field. The proof is the argument of Corollary~\ref{c.localfield}, with the local lifting of Lemma~\ref{l.local} replaced by a global one, built from the kernel of Theorem~\ref{thm:kernel}.

\begin{proof}[Proof of Theorem~C(b)]
Let $t$, $M$ and $(C_n)$ be as in Theorem~\ref{thm:kernel}. For $v\in X$ and $\lambda\in\mathcal A_t$ put
\[
S_\lambda(v)=\sum_{k\in\Z}\lambda^{-k}\,C_k(v).
\]
For fixed $v$, the terms are bounded by $M(t/|\lambda|)^k\norm v$ for $k\ge0$ and by $M(t|\lambda|)^{|k|}\norm v$ for $k<0$. So the series converges absolutely and uniformly on compact subsets of $\mathcal A_t$, and $\lambda\mapsto S_\lambda(v)$ is holomorphic on $\mathcal A_t$. Applying $T$ termwise, and using $TC_k=C_{k+1}$ for $k\neq0$ and $TC_0=C_1-I$,
\[
TS_\lambda(v)=\sum_{k\in\Z}\lambda^{-k}\,C_{k+1}(v)-v=\lambda S_\lambda(v)-v .
\]
That is,
\begin{equation}\label{e.globallift}
(T-\lambda I)S_\lambda(v)=-v\qquad(\lambda\in\mathcal A_t,\ v\in X).
\end{equation}
In particular, $T-\lambda I$ is surjective for every $\lambda\in\mathcal A_t$.

Now let $v_0\neq0$ with $Tv_0=\lambda_0v_0$, $\lambda_0\in\T$, and put
\[
F(\lambda)=v_0-(\lambda-\lambda_0)\,S_\lambda(v_0)\qquad(\lambda\in\mathcal A_t).
\]
Then $F$ is holomorphic on $\mathcal A_t$, $F(\lambda_0)=v_0$, and, by~\eqref{e.globallift},
\[
(T-\lambda I)F(\lambda)=(\lambda_0-\lambda)v_0+(\lambda-\lambda_0)v_0=0.\qedhere
\]
\end{proof}

Now the two pictures meet. The field $F$ built in the proof is holomorphic on the whole annulus $\mathcal A_t$, so part~(a) applies to it: there is a vector $p$ with $F=F_p$, namely the Laurent coefficient of order $0$ of $F$. We can compute it. Since
\[
(\lambda-\lambda_0)S_\lambda(v_0)=\sum_{k\in\Z}\lambda^{1-k}C_k(v_0)-\lambda_0\sum_{k\in\Z}\lambda^{-k}C_k(v_0),
\]
the coefficient of order $0$ of this series is $C_1(v_0)-\lambda_0C_0(v_0)$, and therefore
\[
p=v_0-C_1(v_0)+\lambda_0C_0(v_0).
\]

What do we know about this vector? By part~(a), its orbit decays exponentially,
\[
\limsup_{|n|\to\infty}\norm{T^np}^{1/|n|}\le t ,
\]
and $p\neq0$, because $F(\lambda_0)=v_0\neq0$. So the kernel of Dragi\v{c}evi\'c and Pituk turns every eigenvector with eigenvalue on $\T$ into a non-zero exponentially homoclinic point, by an explicit formula. In particular, this gives another proof of Theorem~B(b), with rate any $\tau\in(t,1)$.

The converse direction is Fourier synthesis. The orbit of $p$ is the sequence of Laurent coefficients of $F$, that is, the sequence of Fourier coefficients of $\theta\mapsto F(e^{i\theta})$. So Proposition~\ref{p.synthesis}, fed with this global field instead of a cut-off one, gives back exactly the orbit of $p$.

We can now compare the two pictures. The first one starts from an eigenvector and would like to have a holomorphic field of eigenvectors on a whole annulus, but by elementary means it can only build such a field locally, and then it has to cut it off. The second one uses the shadowing property to build the field globally, and reads it, in Fourier coordinates, as an exponentially homoclinic orbit.

\begin{remark}
Identity~\eqref{e.globallift} is a holomorphic lifting on $\mathcal A_t$: every $x\in X$ is $(T-\lambda I)h(\lambda)$ for the holomorphic map $h(\lambda)=-S_\lambda(x)$. A deep theorem of Leiterer~\cite[Thm.~5.1]{Lei} gives such liftings on any open set $U$ where $T-\lambda I$ is onto for every $\lambda\in U$ (see Laursen--Neumann~\cite[Prop.~1.3]{LNglasgow}); with it, Theorem~C(b) holds on the largest annulus around $\T$ where $T-\lambda I$ is onto. Under the shadowing property, the kernel of Dragi\v{c}evi\'c and Pituk provides the lifting by an explicit formula.
\end{remark}

\section{Average shadowing}\label{s.average}

In this last section we prove Theorem~D. We follow the definitions of~\cite{JWL}, which go back to Blank~\cite{Bla} and Gu~\cite{Gu}. Let $T\in\B$ be invertible and $\delta>0$. A sequence $(x_n)_{n\in\Z}$ is a \emph{$\delta$-average-pseudo-orbit} if there is an integer $N\ge1$ such that
\[
\frac1n\sum_{i=0}^{n-1}\norm{x_{i+j+1}-Tx_{i+j}}<\delta\qquad\text{for all }n\ge N\text{ and }j\in\Z .
\]
The operator $T$ has the \emph{average shadowing property} (ASP) if for every $\varepsilon>0$ there is $\delta>0$ such that every $\delta$-average-pseudo-orbit $(x_n)$ is $\varepsilon$-shadowed on average by some $q\in X$, that is,
\[
\limsup_{n\to\infty}\frac1n\sum_{i=0}^{n-1}\norm{x_i-T^iq}<\varepsilon .
\]

Alves, Bernardes and Messaoudi~\cite[Sect.~5]{ABM} call this the \emph{positive} average shadowing property; they work with sequences indexed by $n\ge0$, which for invertible $T$ gives the same notion (extend the sequence backwards by an exact orbit). They reserve the name average shadowing property for the symmetric version, in which the last condition is replaced by
\[
\limsup_{n\to\infty}\frac1{2n+1}\sum_{j=-n}^{n}\norm{x_j-T^jq}<\varepsilon .
\]
Theorem~D holds for both versions. We write the proof for the one-sided one, and indicate the changes for the symmetric one.

A sequence $(x_n)_{n\in\Z}$ is an \emph{asymptotic average pseudo-orbit} if
\[
\frac1n\sum_{i=0}^{n-1}\norm{x_{i+1}-Tx_i}\to0\qquad\text{and}\qquad\frac1n\sum_{i=1}^{n}\norm{x_{-i+1}-Tx_{-i}}\to0\qquad(n\to\infty),
\]
and $T$ has the \emph{asymptotic average shadowing property} (AASP) if every asymptotic average pseudo-orbit $(x_n)$ is asymptotically shadowed on average by some $q\in X$, that is,
\[
\frac1n\sum_{i=0}^{n-1}\norm{x_i-T^iq}\to0\qquad\text{and}\qquad\frac1n\sum_{i=1}^{n}\norm{x_{-i}-T^{-i}q}\to0\qquad(n\to\infty).
\]
Bernardes and Bonilla~\cite[Sect.~5]{BB} use the symmetric version of AASP, in which both pairs of conditions are replaced by the symmetric averages $\frac1{2n+1}\sum_{j=-n}^n$ of the same quantities. Theorem~D also holds for it, with the changes indicated in the proof.

\subsection*{What was known}
Jiao, Wang and Li proved that every generalized hyperbolic operator, in particular every hyperbolic one, has ASP and AASP~\cite[Thm.~3, Cor.~4.1]{JWL} (for AASP see also~\cite[Thm.~34]{BB}). They also proved that ASP and AASP are equivalent to hyperbolicity in finite dimension~\cite[Prop.~1]{JWL}, and, using a weighted shift of~\cite{BCDMP}, that neither of them implies hyperbolicity in general (see~\cite[Example~4.1]{JWL}).

Alves, Bernardes and Messaoudi proved that generalized hyperbolic operators have the symmetric ASP~\cite[Prop.~13]{ABM}. They also characterized hyperbolicity through it: an invertible operator is hyperbolic if and only if it is average expansive and has the symmetric ASP~\cite[Thm.~14]{ABM}. Here $T$ is \emph{average expansive} if
\[
\sup_{n\ge1}\frac1{2n+1}\sum_{j=-n}^n\norm{T^jx}=\infty\qquad\text{for every }x\neq0 .
\]

Bernardes and Bonilla proved that the shadowing property implies the symmetric ASP and AASP~\cite[Thm.~34, Cor.~35]{BB}. They solve the equation of the pseudo-orbit with a Green-type formula, built from a map $B\colon X\to X$ which is only required to satisfy $B(sx)=sB(x)$ for $s\ge0$ and
\[
\limsup_{n\to\infty}\norm{T^n\circ B}^{1/n}<1,\qquad\limsup_{n\to\infty}\norm{T^{-n}\circ(I-B)}^{1/n}<1 ;
\]
such a map exists under the shadowing property by~\cite[Thm.~3.2]{DP2}. In fact $B=C_1$ is such a map (see the remarks after Theorem~\ref{thm:kernel}). Since
\[
C_k=T^{k-1}C_1\quad(k\ge1)\qquad\text{and}\qquad C_k=-T^{k-1}(I-C_1)\quad(k\le0),
\]
with this choice their formula is exactly the Green operator~\eqref{eq:green}. So the first part of the proof below is their argument, written in the language of Section~\ref{s.green}.

The converse implications are new. They are the averaging argument of Section~\ref{s.fourier}, combined with the spectral characterization of shadowing of Dragi\v{c}evi\'c and Pituk~\cite[Thm.~2.2]{DP1}:
\[
T\text{ has the shadowing property}\iff T-\lambda I\text{ is surjective for every }\lambda\in\T .
\]

\subsection*{Proof of Theorem~D}
We split the proof into four steps.

\begin{proof}[Step 1: the Green operator on sequences of slow growth]
Let $t$, $M$ and $(C_n)$ be as in Theorem~\ref{thm:kernel}. Proposition~\ref{prop:green}(a),(b) extends to every sequence $z$ with
\[
\sum_{m\in\Z}t^{|m|}\norm{z_m}<\infty ,
\]
with the following estimate in place of the boundedness of $z$: since $|n-m|\ge|m|-|n|$,
\[
\sum_{m\in\Z}t^{|n-m|}\norm{z_m}\le t^{-|n|}\sum_{m\in\Z}t^{|m|}\norm{z_m}<\infty\qquad(n\in\Z).
\]
So the series~\eqref{eq:green} converges absolutely, $\Per(Gz)=z$, and~\eqref{eq:greenbound} holds. (For ASP, $z$ will be bounded; the extension is only needed for AASP.)

Now let $(x_n)$ be any sequence whose errors $z_n=x_{n+1}-Tx_n$ satisfy $\sum_mt^{|m|}\norm{z_m}<\infty$, and put
\[
w=Gz\qquad\text{and}\qquad p=x_0-w_0 .
\]
By Lemma~\ref{lem:corresp}, $x_n-T^np=w_n$ for all $n$. So the shadowing errors of $p$ are controlled by~\eqref{eq:greenbound}. To average it over windows, put
\[
A_n(j)=\frac1n\sum_{i=0}^{n-1}\norm{z_{i+j}}\qquad(n\ge1,\ j\in\Z).
\]
Then, for $n\ge1$ and any $j\in\Z$,
\begin{equation}\label{e.avgreen}
\frac1n\sum_{i=0}^{n-1}\norm{x_{i+j}-T^{i+j}p}\le M\sum_{k\in\Z}t^{|k|}\,A_n(j-k).
\end{equation}
In words: the averaged shadowing error is a weighted average of the averaged errors of the pseudo-orbit.
\end{proof}

\begin{proof}[Step 2: shadowing implies ASP and AASP]
\emph{ASP.} Let $\varepsilon>0$, put
\[
\delta=\frac{\varepsilon(1-t)}{2M(1+t)},
\]
and let $(x_n)$ be a $\delta$-average-pseudo-orbit, with $N$ as in the definition. Each error is controlled by a window of length $N$,
\[
\norm{z_j}\le\sum_{i=0}^{N-1}\norm{z_{i+j}}<N\delta\qquad(j\in\Z),
\]
so $z$ is bounded, and $A_n(j)<\delta$ for all $n\ge N$ and $j\in\Z$. By~\eqref{e.avgreen} with $j=0$, for $n\ge N$,
\[
\frac1n\sum_{i=0}^{n-1}\norm{x_i-T^ip}\le M\,\frac{1+t}{1-t}\,\delta=\frac\varepsilon2 .
\]
For the symmetric version, apply~\eqref{e.avgreen} with $n$ replaced by $2n+1\ge N$ and $j=-n$.

\emph{AASP.} Let $(x_n)$ be an asymptotic average pseudo-orbit. The averages
\[
\frac1n\sum_{i=0}^{n-1}\norm{z_i}\qquad\text{and}\qquad\frac1n\sum_{i=1}^{n}\norm{z_{-i}}
\]
tend to $0$, so they are bounded by some $\Lambda$. Then
\[
\norm{z_m}\le(|m|+1)\Lambda\qquad(m\in\Z),
\]
and in particular $\sum_mt^{|m|}\norm{z_m}<\infty$, so Step~1 applies. Splitting the sum defining $A_n(-k)$ into negative and non-negative indices,
\[
A_n(-k)\le\frac{|k|\Lambda}n+\frac1n\sum_{i=0}^{n+|k|-1}\norm{z_i}\qquad(n\ge1,\ k\in\Z).
\]
For fixed $k$, the right-hand side tends to $0$ as $n\to\infty$, and it is at most $(2|k|+1)\Lambda$. Since
\[
\sum_{k\in\Z}t^{|k|}(2|k|+1)<\infty ,
\]
dominated convergence in~\eqref{e.avgreen}, with $j=0$, gives
\[
\frac1n\sum_{i=0}^{n-1}\norm{x_i-T^ip}\to0 .
\]
The backward averages are treated in the same way.

For the symmetric version, let $\Lambda$ bound the symmetric averages of $\norm{z_j}$; then $\norm{z_m}\le(2|m|+1)\Lambda$. Moreover, the symmetric average of $\norm{z_{i-k}}$ over $|i|\le n$ is at most
\[
\frac{2n+2|k|+1}{2n+1}\cdot\frac1{2(n+|k|)+1}\sum_{|j|\le n+|k|}\norm{z_j},
\]
which tends to $0$ and is at most $(2|k|+1)\Lambda$. Dominated convergence concludes as before.
\end{proof}

\begin{proof}[Step 3: ASP implies shadowing]
By~\cite[Thm.~2.2]{DP1}, it is enough to show that $T-\lambda I$ is onto for every $\lambda\in\T$. Let $\delta$ correspond to $\varepsilon=1$ in the definition of ASP, and put $r=\delta/2$. Fix $\lambda\in\T$ and $h\in X$ with $\norm h\le1$.

As in Proposition~\ref{p.surj}, we force the equation with a rotating vector. Let
\[
x_0=0,\qquad x_{n+1}=Tx_n+r\lambda^{n+1}h\qquad(n\in\Z),
\]
forwards, and backwards using that $T$ is invertible. All the errors have norm at most $r<\delta$, so this is a $\delta$-average-pseudo-orbit. By ASP there are $q\in X$ and $N_0$ such that $u_i=x_i-T^iq$ satisfies
\[
\sum_{i=0}^{n-1}\norm{u_i}\le n\qquad(n\ge N_0).
\]
Then $u_{n+1}=Tu_n+r\lambda^{n+1}h$, so, undoing the rotation, $v_n=\lambda^{-n}u_n$ satisfies
\[
v_{n+1}=\lambda^{-1}Tv_n+rh .
\]

Now we only control $u$ on average, not pointwise, so we have to choose the end of the averaging window with some care. We claim that
\[
\liminf_{n\to\infty}\frac{\norm{u_n}}n=0 .
\]
Otherwise there are $\eta>0$ and $n_1$ with $\norm{u_n}\ge\eta n$ for $n\ge n_1$, and then $\sum_{i=0}^{n-1}\norm{u_i}\ge\eta\sum_{i=n_1}^{n-1}i$ grows quadratically, a contradiction. So, given $\eta>0$, there is $N\ge N_0$ with
\[
\norm{u_N}\le\eta N\qquad\text{and}\qquad\norm{u_0}\le\eta N .
\]
By Lemma~\ref{l.average}, applied to $(v_n)$ with $L_0=0$, $L_1=N$, $y=rh$ and $e_n=0$, the average $a$ satisfies
\[
\norm a\le\frac1N\sum_{i=0}^{N-1}\norm{u_i}\le1\qquad\text{and}\qquad\norm{(T-\lambda I)a-rh}\le\frac{\norm{v_N}+\norm{v_0}}N\le2\eta .
\]
Since $\eta$ and $h$ are arbitrary,
\[
\overline{(T-\lambda I)(B_1)}\supset B_r,\qquad\text{that is,}\qquad\overline{(T-\lambda I)(B_{1/r})}\supset B_1 ,
\]
and Lemma~\ref{l.banach} shows that $T-\lambda I$ is onto.

For the symmetric version, the shadowing on average gives $\sum_{j=-n}^n\norm{u_j}\le2n+1$ for large $n$, hence
\[
\sum_{i=0}^{n-1}\norm{u_i}\le3n ,
\]
and the same argument gives $\overline{(T-\lambda I)(B_3)}\supset B_r$.
\end{proof}

\begin{proof}[Step 4: AASP implies shadowing]
Here there is no $\delta$ in the definition, and we get the uniformity from the Baire category theorem. Let
\[
E=\Big\{z\in\ell^\infty(\Z;X):\ z_n=0\text{ for }n<0\text{ and }\frac1n\sum_{i=0}^{n-1}\norm{z_i}\to0\Big\}.
\]
This is a closed subspace of $\ell^\infty(\Z;X)$, since the averages of $\norm{z_i}$ and $\norm{z'_i}$ differ by at most $\norm{z-z'}_\infty$; so $E$ is a Banach space. For $d\ge1$, let $F_d$ be the set of $z\in E$ for which there is a sequence $(u_n)_{n\ge0}$ with
\[
u_{n+1}=Tu_n+z_n\quad(n\ge0)\qquad\text{and}\qquad\sum_{i=0}^{n-1}\norm{u_i}\le dn\quad(n\ge1).
\]
Each $F_d$ is convex and symmetric, since convex combinations and negatives of solutions are solutions.

We claim that $\bigcup_dF_d=E$. Given $z\in E$, let
\[
x_0=0,\qquad x_{n+1}=Tx_n+z_n\qquad(n\in\Z),
\]
so that $x_n=0$ for $n<0$. This is an asymptotic average pseudo-orbit, AASP gives $q$, and $u_n=x_n-T^nq$ solves the equation, with averages $\frac1n\sum_{i<n}\norm{u_i}$ tending to $0$, hence bounded. This proves the claim. By the Baire category theorem some $\overline{F_d}$ has non-empty interior in $E$; by symmetry and convexity it contains a ball
\[
\{z\in E:\ \norm z_\infty\le\rho\},\qquad\rho>0 .
\]

Now we test this ball against a rotating forcing of finite length. Fix $\lambda\in\T$, $h\in X$ with $\norm h\le1$, an integer $N\ge4$ and $\eta>0$, and let
\[
z_n=\rho\lambda^{n+1}h\quad(0\le n<N),\qquad z_n=0\quad\text{otherwise}.
\]
Then $z\in E$ and $\norm z_\infty\le\rho$, so there are $z'\in F_d$ with $\norm{z-z'}_\infty\le\eta$ and a corresponding solution $(u_n)_{n\ge0}$. The sequence $v_n=\lambda^{-n}u_n$ satisfies
\[
v_{n+1}=\lambda^{-1}Tv_n+\rho h+e_n\qquad(0\le n<N),
\]
where $e_n=\lambda^{-n-1}(z'_n-z_n)$ satisfies $\norm{e_n}\le\eta$.

It remains to choose a window $[L_0,L_1)$ inside $[0,N)$ whose end points have small $u$, and which is long. Since $\sum_{i<m}\norm{u_i}\le dm$ with $m=\lfloor N/4\rfloor\ge1$, there is
\[
L_0<m\qquad\text{with}\qquad\norm{u_{L_0}}\le d .
\]
Since $\sum_{i<N}\norm{u_i}\le dN$ and the interval $[\lceil N/2\rceil,N)$ contains at least $N/4$ integers, there is
\[
L_1\in[\lceil N/2\rceil,N)\qquad\text{with}\qquad\norm{u_{L_1}}\le4d .
\]
Then $\ell=L_1-L_0\ge N/4$, and Lemma~\ref{l.average}, applied to $(v_n)$, gives $a$ with
\[
\norm a\le\frac1\ell\sum_{i<N}\norm{u_i}\le4d\qquad\text{and}\qquad\norm{(T-\lambda I)a-\rho h}\le\eta+\frac{5d}\ell\le\eta+\frac{20d}N .
\]
Since $\eta$, $N$ and $h$ are arbitrary,
\[
\overline{(T-\lambda I)(B_{4d})}\supset B_\rho ,
\]
Lemma~\ref{l.banach} shows that $T-\lambda I$ is onto, and~\cite[Thm.~2.2]{DP1} concludes.

For the symmetric version the same proof works. For $z$ supported on $n\ge0$, the symmetric averages of $\norm{z_j}$ tend to $0$ if and only if the forward ones do, the pseudo-orbit $(x_n)$ vanishes for $n<0$, and a bound
\[
\frac1{2n+1}\sum_{j=-n}^n\norm{u_j}\le d'\qquad\text{gives}\qquad\sum_{i=0}^{n-1}\norm{u_i}\le3d'n .\qedhere
\]
\end{proof}

Steps~2, 3 and~4 prove the equivalences, and the characterization of hyperbolicity then follows from Theorem~\ref{thm:DP}. This completes the proof of Theorem~D.

\begin{remark}
The proofs that ASP and AASP imply shadowing use only forward averages, and the invertibility of $T$ enters only to extend the pseudo-orbits backwards, which is not needed for sequences indexed by $n\ge0$. Recall that an arbitrary $T\in\B$ has the \emph{positive shadowing property} if the definition of shadowing holds for sequences $(x_n)_{n\ge0}$, with $\norm{x_n-T^nq}\le\varepsilon$ for $n\ge0$. In the same way, the \emph{positive} ASP and AASP of $T$ are defined with sequences $(x_n)_{n\ge0}$, windows $\{j,\dots,j+n-1\}$ with $j\ge0$, and forward averages only. The proofs above show that the positive ASP, or the positive AASP, implies that $T-\lambda I$ is onto for every $\lambda\in\T$, hence the positive shadowing property, by~\cite[Thm.~2.4]{DP1}.
\end{remark}

A vector $x$ with bounded orbit has bounded symmetric averages of $\norm{T^jx}$, so average expansivity forces $\Ec=\{0\}$, and in particular $\Hom(T)=\{0\}$. So the last assertion of Theorem~D, for the symmetric ASP, contains the non-trivial implication of~\cite[Thm.~14]{ABM}. The proof there is different: it first shows that $T$ is uniformly expansive, and then builds the hyperbolic splitting by hand.

\sloppy
\section*{Acknowledgements}
Alexander Arbieto was partially supported by CAPES -- Finance Code 001, CNPq Grant 307877/2025-6, CNPq Projeto Universal, PRONEX-Dynamical Systems and FAPERJ ``Programa Cientista do Nosso Estado'', E-26/200.281/2026.

During the production of this text an LLM was used to assist in checking proofs and correcting the writing.

\end{document}